\documentclass[11pt]{article}
\usepackage[hmargin=1in,vmargin=0.96in]{geometry}
\usepackage{amsmath,amssymb,amsthm,mathtools}
\usepackage{microtype}
\usepackage[hidelinks]{hyperref}
\hypersetup{pdftitle={Simple real zeros of genus-zero deformed monotone Hurwitz polynomials},pdfauthor={Bowen Zuo and Xiaojuan Luo}}
\newtheorem{theorem}{Theorem}
\newtheorem{lemma}[theorem]{Lemma}
\newtheorem{proposition}[theorem]{Proposition}
\newcommand{\ii}{\mathrm{i}}
\newcommand{\R}{\mathbb R}
\newcommand{\Q}{\mathbb Q}
\newcommand{\dd}{\mathrm d}
\newcommand{\ee}{\mathrm e}
\newcommand{\fall}[2]{#1^{\underline{#2}}}
\DeclareMathOperator{\Ima}{Im}
\DeclareMathOperator{\Rea}{Re}
\title{\vspace*{-20pt}Simple real zeros of genus-zero\\deformed monotone Hurwitz polynomials}
\author{Bowen Zuo and Xiaojuan Luo\\[1pt]
  \small School of Information Science and Engineering\\[-1pt]
  \small East China University of Science and Technology\\[1pt]
  \small Corresponding author\quad Xiaojuan Luo\enspace
  \href{mailto:luoxj@ecust.edu.cn}{\texttt{luoxj@ecust.edu.cn}}}
\date{\vspace{-10pt}}
\begin{document}
\maketitle
\begin{abstract}
For every permutation of size \(d\ge2\), the genus-zero deformed
monotone Hurwitz polynomial has a simple zero at the origin and
\(d-2\) distinct negative zeros, all simple. This proves the genus-zero
case of Conjecture~3.13 of Coulter, Do and Moskovsky. We turn the
planar cylinder generating function into a weighted sum of products
obtained by deleting labelled roots. Partial symmetrization gives
real-rootedness. To prove simplicity even when several labels have
the same value, we compare two families of perturbations with
successive derivatives of a single real-rooted polynomial.
\end{abstract}

\section{The problem and the result}
Fix \(d\ge1\) and \(\sigma\in S_d\) of cycle type
\(\mu=(\mu_1,\ldots,\mu_n)\), including all fixed points. Put
\(r=d+n-2\). Consider words of transpositions satisfying
\[
 \tau_1\cdots\tau_r=\sigma,\qquad
 \tau_j=(a_j\,b_j),\quad 1\le a_j<b_j\le d,\qquad
 b_1\le\cdots\le b_r,
\]
where the rightmost factor acts first. Require that the subgroup generated
by the factors act transitively on \(\{1,\ldots,d\}\).
The genus-zero polynomial of Coulter, Do and Moskovsky
(CDM) \cite[Defs.~2.10, 2.11 and 3.1]{cdm} is
\[
 H_\mu(t)=\frac{1}{\mu_1\cdots\mu_n}
 \sum_{\text{such words}} t^{|\{b_j:1\le j\le r\}|}.
\]
The sum is for one fixed target. Its value depends only on the cycle
type, as we recall below. We abbreviate \(H_{(a,b)}\) to \(H_{a,b}\) and
use the same convention for other indexed polynomials.

\begin{theorem}\label{thm:main}
If \(d=1\), then \(H_{(1)}=1\). For \(d\ge2\), \(H_\mu\) has degree \(d-1\), and its zeros consist of \(0\) and \(d-2\) distinct strictly negative numbers, all simple.
\end{theorem}
The empty word gives the case \(d=1\). At \(d=2\) the two polynomials
are \(H_{(2)}=t/2\) and \(H_{(1,1)}=t\). The theorem treats all positive
cycle lengths, with arbitrary repetitions, at genus zero. The positive
genera in CDM Conjecture~3.13 and the interlacing assertion of
Conjecture~3.14 lie outside its scope.

\paragraph{Independence of the target within a class.}
Put \(J_b=\sum_{1\le a<b}(a\,b)\) in the group algebra. These elements
commute since \(J_b\) commutes with \(S_{b-1}\). Without the transitivity
condition, the sum of the words of all lengths as group elements, weighted by length
and distinct upper entries, is
\[
 \prod_{b=1}^d\left(1+t\sum_{m\ge1}(zJ_b)^m\right)
 =\frac{\prod_b(1+(t-1)zJ_b)}{\prod_b(1-zJ_b)} .
\]
Each product on the right is central, since
\(\prod_b(1+uJ_b)=\sum_{\pi\in S_d}u^{d-\#\mathrm{cycles}(\pi)}\pi\)
by inserting the largest letter into a cycle or leaving it fixed.
Transitive counts follow by induction on \(d\). Subtract the words
with several orbits by partitioning the target cycles into their
orbit blocks. On each block the increasing relabelling preserves
monotonicity. The transitive subwords merge uniquely in order of
upper entry since different blocks use disjoint letters, and their
weights multiply. Every subtracted term thus depends only on the
cycle lengths.

\paragraph{Prior results.}
CDM proved the degree and symmetry and settled the single-cycle case
in genus zero \cite[Props.~3.9 and 3.17]{cdm}. Their cut-and-join
recursion with first part \(1\) gives, for nonempty \(\nu\),
\[
 H_{(1,\nu)}=\sum_j (\nu_j+1)H_{\nu+e_j},
\]
where \(e_j\) is the \(j\)-th unit vector
\cite[Prop.~4.5]{motion}. In particular \(H_{1,d-1}=dH_{(d)}\)
for \(d\ge2\) \cite[Cor.~10.1]{aur}. For general \(\nu\) the right
side is a sum whose real-rootedness requires further argument.
The preprint \cite[Thm.~5.2]{motion} reports simple real zeros at
every genus for the 132 profiles with \(4\le d\le10\).

Theorem~\ref{thm:main} appeared in Bowen Zuo's preprint
\cite[Thm.~1]{zuo}. The contribution there is a uniform proof for
unbounded size and number of cycles, including simplicity. This
revision details the cylinder normalization and the perturbation
argument and distinguishes two versions of the formal proof.

\paragraph{Change of variable and plan.}
Write \(P_k\) for the Legendre polynomial normalized by \(P_k(1)=1\), and set
\[
 x=(1+t)/(1-t),\qquad G_\mu(x)=(1-t)^{-d}H_\mu(t).
\]
A term \(t^j\) of \(H_\mu\) transforms to \(2^{-d}(x-1)^j(x+1)^{d-j}\). For \(d\ge2\) every word has at least one and at most \(d-1\) distinct upper entries. Both endpoints are therefore zeros of \(G_\mu\). If \(G_\mu\) has degree \(d\) with \(d\) simple real roots in \([-1,1]\), the inverse \(t=(x-1)/(x+1)\) gives Theorem~\ref{thm:main}. Indeed each linear factor
\(x-r\) contributes \((1-r)+(1+r)t\) after clearing denominators.
The simple endpoint \(-1\) contributes a nonzero constant and \(1\)
gives the simple zero at the origin. On \((-1,1)\) the map
\(r\mapsto(r-1)/(r+1)\) is injective and strictly negative.

For one and two cycles we use Legendre identities directly. With
three or more cycles we distinguish three of them. They give one
block of roots, and each remaining cycle gives another block. The
cylinder formula of Bonzom, Chapuy, Charbonnier and Garcia-Failde
\cite{bccg} supplies the coefficients of a deletion rule on these
blocks. The rule preserves real-rootedness, while the number of
blocks bounds the possible coincidences of roots.

\section{One and two marked cycles}
We use the Legendre identities
\[
 (j+1)P_{j+1}=(2j+1)xP_j-jP_{j-1},\qquad
 (x^2-1)P'_j=j(xP_j-P_{j-1})\qquad(j\ge1).
\]
Both follow by coefficient comparison in the generating function
\(\sum_{j\ge0}P_j(x)z^j=(1-2xz+z^2)^{-1/2}\), after differentiation
in \(z\) and \(x\), respectively. In particular \(P_j(-x)=(-1)^jP_j(x)\)
and \(P'_j(1)=j(j+1)/2\).

\paragraph{One cycle.} Put \(s_0=1-t\),
\(A(X)=\sum_{a\ge1}aH_{(a)}X^a\),
\(F(X,Y)=\sum_{a,b\ge1}H_{a,b}X^aY^b\), and
\(B_X=(1-2(1+t)X+s_0^2X^2)^{1/2}\), with constant term one.
For one cycle, \cite[Thm.~3.7]{cdm} gives
\(A=X-s_0XA+A^2\), hence \(2A=1+s_0X-B_X\).
Since \(1/B_X=\sum_{j\ge0}s_0^jP_j(x)X^j\), extracting the coefficient
of \(X^d\) from \(B_X=B_X^2/B_X\) gives, for \(d\ge2\),
\[
 2dG_{(d)}=2xP_{d-1}-P_d-P_{d-2}
 =\frac{xP_{d-1}-P_{d-2}}d
 =\frac{(x^2-1)P'_{d-1}}{d(d-1)} .
\]
The last two steps use Bonnet's recurrence and the Legendre derivative
identity. By Rodrigues' formula
\(P_j=(2^j j!)^{-1}\partial_x^j(x^2-1)^j\),
integration by parts gives orthogonality to every polynomial of degree
less than \(j\) on \([-1,1]\). If \(P_j\) changed sign fewer than \(j\)
times there, multiplication by the product of the corresponding linear
factors would contradict orthogonality. Thus the \(d-1\) simple zeros of \(P_{d-1}\) lie in \((-1,1)\).
Rolle's theorem accounts for every zero of its derivative, including
the empty list for \(d=2\).

\paragraph{Two cycles.}
The join term and the two ordered choices of component
carrying the second boundary in the disconnected cut give
\[
 XF_X=\sum_{a,b\ge1}(a+b)H_{(a+b)}X^aY^b
       -s_0X(XF_X)+2A(X)(XF_X).
\]
Moving the last two terms to the left and summing the finite geometric
series at each total degree yields
\[
 B_X XF_X=\frac{YA(X)-XA(Y)}{X-Y}=B_Y YF_Y .
\]
The rightmost equality follows by symmetry. Substitution for \(A\) gives
\[
 2(X F_X+Y F_Y)=\frac{1-s_0^2XY}{B_XB_Y}-\frac1{B_X}-\frac1{B_Y}+1,
\]
using \(Y B_X^2-X B_Y^2=-(X-Y)(1-s_0^2XY)\).
Thus, for \(a,b\ge1\), extracting \(X^aY^b\) gives
\begin{equation}\label{eq:two}
 G_{a,b}(x)=D_{a,b}(x)/(2(a+b)),\qquad
 D_{a,b}=P_aP_b-P_{a-1}P_{b-1}.
\end{equation}

\paragraph{Separation of the zeros.}
Set \(E_{a,b}=D_{a,b}/(x^2-1)\). Its degree is \(m=a+b-2\), its leading coefficient is positive, and \(E_{a,b}(1)=(a+b)/2\), \(E_{a,b}(-1)=(-1)^m(a+b)/2\). Set \(W_j=P'_jP_{j-1}-P_jP'_{j-1}\), \(T_j=P_j^2-P_{j-1}P_{j+1}\). Bonnet's recurrence gives
\[
 (j+1)W_{j+1}=(2j+1)P_j^2+jW_j,\quad
 (j+1)T_j=(j-1)T_{j-1}+(P_j-xP_{j-1})^2+(1-x^2)P_{j-1}^2
\]
for the second identity at \(j\ge2\). Thus \(W_j>0\) and \(T_j>0\) on \((-1,1)\), starting with \(W_1=1,T_1=(1-x^2)/2\). Consecutive Legendre polynomials cannot vanish together by the recurrence
and \(P_0=1\). At a root \(r\in(-1,1)\) of \(E_{a,b}\) the vectors \((P_{b-1},P_b)\) and \((P_a,P_{a-1})\) are proportional, with nonzero ratio \(\lambda\) in this order. Indeed \(D'_{a,b}(r)=\lambda W_a(r)+W_b(r)/\lambda\)
and \(D_{a+1,b}(r)=-\lambda T_a(r)\). The common divisor \(r^2-1\) cancels in the ratio, giving
\[
 \frac{E_{a+1,b}(r)}{E'_{a,b}(r)}
 =-\frac{\lambda^2T_a(r)}{\lambda^2W_a(r)+W_b(r)}<0.
\]
At the \(i\)-th of \(m\) ordered simple old roots the sign of
\(E'_{a,b}\) is \((-1)^{m-i}\) because the leading coefficient is positive.
The endpoint signs and this alternating sign at each ordered old root produce a new root in every intervening and outside interval within \((-1,1)\). When there are no old roots the two endpoints have opposite signs. The degree exhausts these roots. Induction from \(E_{1,1}=1\), using symmetry in \(a,b\), proves the result at two cycles.

\section{From the planar cylinder to three marked cycles}\label{sec:cyl}
Assume henceforth that \(n\ge3\).
Choose three exterior lengths \(m_1,m_2,m_3\) of sum \(c\). The remaining \(s=n-3\) lengths \(k_i\) have distinct labels \(i\in I=\{1,\ldots,s\}\), including when their values agree. Put \(d=c+\sum k_i\). For \(y=\cos\theta\), \(h=\sin\theta\), define
\[
 Q_m=P_{m-1}(y)+\ii h P'_{m-1}(y)/m,\quad Z=\ee^{2\ii\theta}\prod_{\ell=1}^3Q_{m_\ell},
 \quad f=-h\,\Ima Z/2,\qquad g=\Rea Z/2.
\]
To see the degree bounds, expand \(\ee^{\ii\theta}=y+\ii h\)
and use \(h^2=1-y^2\). Counting \(y,h\) with degree one gives degree
at most \(c-1\) for \(Z\), and its imaginary part is divisible by \(h\).
Thus \(\deg f\le c,\ \deg g\le c-1\). Both \(f,g\) are ordinary real polynomials. Write \(\Theta_i=yP_{k_i}-P_{k_i-1}\), \(\Pi_i=P_{k_i}\), and introduce labelled times \(q_i\). The formal chart with \(V=1,Y=x\) at zero times is
\begin{equation}\label{eq:chart}
 w_i=q_iV^{-k_i},\quad V=1-\sum w_i\Pi_i(Y),\quad x=Y-\sum w_i\Theta_i(Y).
\end{equation}
Here and below \(q_S=\prod_{i\in S}q_i\) for \(S\subseteq I\),
and similarly for other families. The last equation reads
\(Y=x+\sum_i w_i\Theta_i(Y)\). Eliminating the \(w_i\) gives a
unique formal solution by iteration, gaining one order in the times
at each step.

\begin{proposition}\label{prop:cyl}
With \(L=1-\sum(k_i+1)w_i\Pi_i,\ B=\sum w_i\Pi'_i,\ J=L^2+(1-y^2)B^2\), the normalized row is the squarefree coefficient in
\begin{equation}\label{eq:source}
 G_\mu(x)=[q_I]\left[\left.V^{-c}\frac{fL+(y^2-1)gB}{J}\right|_{y=Y}\right].
\end{equation}

\end{proposition}

\paragraph{Connected series.}
We derive Proposition~\ref{prop:cyl} in three steps. All equation and
theorem numbers for \cite{bccg} refer to arXiv version~2.
Write \(T\) for the area variable in \cite{bccg}, reserving \(t\)
for the weight of each distinct upper entry, and put \(a=t-1\).
First rescale as in \cite[eq.~(3)]{bccg}, dividing both sets of power
sums by \(\hbar\) and replacing \(u_\pm\) by \(\hbar u_\pm\).
Only then set \(u_+=a\) (numerator), \(u_-=-1\) (denominator) and
the right power-sum variables to \((1,0,\ldots)\). A box of content
\(b\) contributes \((1+a\hbar b)/(1-\hbar b)\), whose denominator is
a formal unit even for \(b=1\). Take a finite left index bound covering all lengths used below.
By \cite[proof of Thm.~4.1, eq.~(4.1)]{cdm} and
\cite[eqs.~(2)--(5)]{bccg}, the connected planar series is
\[
 \mathcal F_T(\mathbf p)
   =\sum_{\mu\ {\rm partition},\,|\mu|>0}
    T^{|\mu|}\frac{H_\mu(t)}{|\operatorname{Aut}\mu|}\prod_i p_{\mu_i},
 \qquad |\operatorname{Aut}\mu|=\prod_{j\ge1}(\#\{i:\mu_i=j\})!.
\]
In the CDM Schur series
replace the left power sums by \(T^jp_j/\hbar\). Homogeneity extracts
\(T^{|\mu|}\) and the exponent \(2g-2+n\) in the logarithm becomes
\(2g-2\), as in the genus convention of \cite{bccg}. Summing ordered
tuples with factor \(1/n!\) gives the stated factorial. Differentiating
once per occurrence of a length cancels it. In particular, for coincident
lengths the coefficient of the product of distinct labels in a sum of
times gives precisely the corresponding repeated derivative.

\paragraph{Cylinder at nonzero background.}
Put \(Z_0=Tz\) for the curve parameter
and temporarily replace \(T^jp_j\) by \(p_j\). With inverse boundary
coordinates \(\xi=T/x_1,\eta=T/x_2\), this absorbs the area variable
coefficient by coefficient. In \cite[eqs.~(6),(7)]{bccg} the positive
parts are \(A_+=U+aZ_0,\ A_-=V-Z_0\). Write
\(B_\pm=1+b_\pm/Z_0+O(Z_0^{-2})\) for the two series with only
negative powers beyond the constant. Taking
the nonnegative parts of \(Z_0/B_-\) and \(Z_0B_+/B_-^2\) gives
\[
 U=1-a b_-,\qquad V=1-b_++2b_- .
\]
Set \(u=aV/U,\ \beta=U/V^2\). In \cite[eq.~(7)]{bccg}, the
coefficient of \(Z_0^{-1}\) for a given \(j\) comes from
\(Z_0^{-j}(A_+/A_-)^j/A_\pm\) multiplied by \(a p_j\)
or \(-p_j\), respectively. Thus
\[
 b_+=u\sum_jp_j\beta^j L_j,\qquad b_-=-\sum_jp_j\beta^j R_j,
\]
where, by writing \(v=Z_0/V\),
\[
 L_j=[v^{j-1}](1+uv)^{j-1}(1-v)^{-j},\qquad
 R_j=[v^{j-1}](1+uv)^j(1-v)^{-j-1}.
\]
The boundary curve \(\mathcal Z(x_1)\) of \cite[eq.~(8)]{bccg}
satisfies \(T\mathcal Z(x_1)/V=W(\xi)\), with
\[
 W(\xi)=\beta\xi\frac{1+uW(\xi)}{1-W(\xi)},\qquad W(0)=0 .
\]
For \(\beta=1\) denote this series by \(W_u\), so \(W(\xi)=W_u(\beta\xi)\).

In the area-absorbed variables Theorem~2.7 of \cite{bccg} now reads
\[
 \partial_{p_m}\partial_{p_l}\mathcal F_1
   =[\xi^m\eta^l]\log\frac{W(\xi)-W(\eta)}{\beta(\xi-\eta)}
   =\beta^{m+l}H_{(m,l)}(1+u),\qquad m,l\ge1 .
\]
For the first equality, let
\(\Delta=(W(\xi)-W(\eta))/(\beta(\xi-\eta))\), a formal unit with
constant coefficient one. With \(\mathcal Z(x)\) as in \cite[eq.~(8)]{bccg},
\[
 \frac{\mathcal Z(x_1)-\mathcal Z(x_2)}{x_1-x_2}=-\frac{V\beta}{x_1x_2}\Delta .
\]
Taking the mixed logarithmic derivative gives the difference of
kernels in \cite[Thm.~2.7]{bccg} on the left and
\(\partial_{x_1}\partial_{x_2}\log\Delta\) on the right, since the
prefactor contributes zero. In the coefficient of
\(x_1^{-m-1}x_2^{-l-1}\) both sides have a factor \(ml T^{m+l}\).
On the series side the rooting operators in \cite[eq.~(5)]{bccg} supply \(ml\)
and the two marked times supply \(T^{m+l}\). On the curve side
the same factor comes from differentiating \(\xi^m\eta^l\).
Cancel it coefficientwise, taking the two boundary derivatives
before truncating the background times.
For the second equality use the same
cylinder at zero background with weight \(1+u\), so that the curve
is \(W_u\), and replace each boundary variable by its \(\beta\)-multiple.

For \(y=-(2+u)/u\), put
\(C_j=\sum_{h=0}^j\binom jh^2(1+u)^h=(-u)^jP_j(y)\),
by the binomial formula for Legendre polynomials.
Changing variables \(v=z/(1+z)\) in the coefficient residues gives
\[
 L_j=C_{j-1},\quad
 R_j=\sum_h\binom jh\binom{j-1}h(1+u)^h,\quad
 2R_j=C_j-uC_{j-1}.
\]
The last identity follows from Pascal's rule, coefficient by coefficient
in \(1+u\). Thus \(uL_j+2R_j=C_j\). Since \(-u\beta=(1-t)/V\)
and \(Vy=-V-2U/a\), the equations for \(U,V\) become
\[
 V=1-\sum_j \widehat q_jV^{-j}P_j(y),\qquad
 Vy=x-\sum_j \widehat q_jV^{-j}P_{j-1}(y),\qquad \widehat q_j=(1-t)^jp_j .
\]
Replacing each \(\widehat q_j\) by the sum of the labelled times
of length \(j\) gives
\eqref{eq:chart}. Normalizing the two exterior lengths by
\((1-t)^{-(m+l)}\) and using \eqref{eq:two} gives
\(V^{-(m+l)}D_{m,l}(Y)/(2(m+l))\),
since \((1+u)\) as a weight corresponds to \(y=-(2+u)/u\). For the other lengths the
same normalization comes from extracting coefficients in the \(q\)'s.
All divisions involving \(1-t\) take place in \(\Q(t)\), and only
cleared polynomial identities are used at special values of \(t\).

\paragraph{Marking the third cycle.}
Take \(m=m_1\), \(l=m_2\). Differentiate the normalized cylinder
with respect to a fresh normalized
time \(q_{\rm new}\) of length \(k=m_3\), then set only that time to
zero, holding \(x\) and the previous times fixed. In the following calculation put \(y=Y\), \(h^2=1-y^2\).
One may work first with formal coefficients adjoining \(h\) to
\(\Q(x)\) at zero time, with \(h^2=1-x^2\) there, lifting it uniquely
to a square root of \(1-Y^2\). Real and imaginary parts mean the
coefficients of \(1,\ii\), with \(\ee^{\ii\theta}=Y+\ii h\). Set \(u_1=-\partial\log V,\ v_1=-\partial Y/h\). For the old labels \(\partial w_i=k_iw_i u_1\)
and the new label gives \(V^{-k}\). Since
\(\Theta_i'=(k_i+1)P_{k_i}\) and \(k_i\Theta_i=(y^2-1)P_{k_i}'\),
equation~\eqref{eq:chart} gives
\[
 Lu_1+hBv_1=V^{-k}P_k(Y),\qquad Lv_1-hBu_1=V^{-k}hP'_k(Y)/k .
\]
For \(f_2=D_{m,l}/(2(m+l))\), the Legendre recurrences give
\((m+l)f_2=-h\,\Ima(\ee^{\ii\theta}Q_mQ_l)/2\) and
\(f_2'=\Rea(\ee^{\ii\theta}Q_mQ_l)/2\). Indeed
\(P_j=yP_{j-1}-h^2P'_{j-1}/j\) and \(hP_j'=j(hP_{j-1}+yhP'_{j-1}/j)\).
In particular, writing \(E=\ee^{\ii\theta}Q_mQ_l\), the normalized
derivative is
\[
 V^{-(m+l)}\big((m+l)f_2u_1-hf_2'v_1\big)
   =-\tfrac h2 V^{-(m+l)}\Ima\big(E(u_1+\ii v_1)\big).
\]
Combining the two equations gives
\[
 (L-\ii hB)(u_1+\ii v_1)=V^{-k}\ee^{\ii\theta}Q_k .
\]
Thus the derivative equals \(-h V^{-c}\Ima(Z/(L-\ii hB))/2\).
Multiplication by \(L+\ii hB\) in numerator and denominator gives
\eqref{eq:source}, independent of the chosen square root. This
completes the proof of Proposition~\ref{prop:cyl}.

\section{A finite differential formula}\label{sec:finite}
We first remove the two changes of variables in \eqref{eq:chart},
then reorganize the resulting derivatives to act on a product with
one factor per block.

\paragraph{The time substitution.}
Work in \(\Q[x][w_i:i\in I]/(w_i^2:i\in I)\). Its positive-degree ideal is nilpotent of index at most \(s+1\). Write \(b(y,w)=\sum w_i\Theta_i(y)\). Iterating \(Y=x+b(Y,w)\) from \(x\) gives its unique solution, since each iteration gains one ideal power. The time substitution \(q_i=w_i A^{k_i}\), \(A=V(Y,w)\), preserves each generator to first order and is triangular in total degree. Denote the top weight \(\sum_i k_i\) by \(K\). The derivation \(E\) on the quotient multiplies \(w_S\) by \(k(S)=\sum_{i\in S}k_i\). The solution \(Y\) and all units with constant term one in the
label variables can be computed in this finite algebra. In particular
the inverse time substitution is obtained recursively by total degree.
For every squarefree series \(F\),
\begin{equation}\label{eq:radial}
 [q_I]F=[w_I]F((w_iA^{k_i})_i)\,A^{-K}(1+EA/A).
\end{equation}
Indeed for \(F=q_S\), the coefficient sought is the \(w_{I\setminus S}\) coefficient of \(A^{-j}-E(A^{-j})/j\), where \(j=K-k(S)>0\), and it vanishes. For \(S=I\) it equals one. Using \(\Theta_i'=(k_i+1)\Pi_i\) and \(k_i\Theta_i=(y^2-1)\Pi_i'\) gives
\[
 L\,EY=(Y^2-1)B,\qquad EA=-\sum k_iw_i\Pi_i-B\,EY,\qquad
 1+EA/A=J/(VL).
\]
Applying \eqref{eq:radial} to \eqref{eq:source} leaves \([w_I]T(Y,w)/L(Y,w)\), where
\(T(y,w)=V^{-d-1}[fL+(y^2-1)gB]\).

\paragraph{The shift in the polynomial variable.}
Put \(v=Y-x\). In a further variable \(z\),
\(z-b(x+z,w)=(z-v)D(z)\), with \(D(v)=1-\partial_y b(Y,w)=L(Y,w)\). Monic division is valid over the quotient. Here \(D\) is one modulo its nilpotent ideal and therefore has polynomial inverse. For every polynomial \(H\), the \(z^{-1}\) coefficient of \(H(z)/(z-v)\) is \(H(v)\), using the finite expansion in \(v\). Evaluate the \(z^{-1}\) coefficient of \(T(x+z,w)/(z-b(x+z,w))\) in this way, then by expansion in \(b\). Equating the two expressions gives
\[
 \frac{T(Y,w)}{L(Y,w)}
 =\sum_{j=0}^{s}\frac{\partial_x^j[T(x,w)b(x,w)^j]}{j!}.
\]
Each \(j\)-subset \(O\) contributes \(j!\) times to \(b^j\). Write \(U=I\setminus O,\ u=|U|,\ c_O=c+k(O)\), and use a subscript set to denote a product. The multinomial expansion of \(V^{-d-1}\) now gives
\begin{equation}\label{eq:residue}
 G_\mu(x)=\sum_{O\subseteq I}\frac{(d+u-1)!}{d!}
 \partial_x^{|O|}\!\left[\Theta_O
      \bigl(c_O f\Pi_U+(x^2-1)g\Pi_U'\bigr)\right].
\end{equation}
The \(f\) coefficient after the displayed factorial is \(d+u-\sum_{i\in U}(k_i+1)=c_O\), and selecting one \(B\) term differentiates \(\Pi_U\). For \(U=\varnothing\) the ratio is \(1/d\), and \(c_O=d\).
Here the derivative of order \(|O|\) acts on the entire bracket,
including the product of the \(\Theta_i\).

\paragraph{One auxiliary variable per block.}
Let \(D=d+s-1\). For a multiaffine polynomial \(A(\mathbf y,x)=\sum_J A_J(x)y_J\), set
\[\mathcal C_D A=\sum_J(-1)^{|J|}\frac{\partial_x^{|J|}A_J}{\fall{D}{|J|}},\qquad \fall{D}{j}=D(D-1)\cdots(D-j+1).\]
Introduce a further slot \(y_0\), and define
\[
 T_0=(g-y_0f)\prod_{i\in I}(\Pi_i-y_i\Theta_i),\qquad
 U_0=-\Bigl(c\partial_{y_0}+\sum_i k_i\partial_{y_i}\Bigr)T_0 .
\]
Then \eqref{eq:residue} becomes
\begin{equation}\label{eq:polar}
 G_\mu=\frac{D!}{d!}\mathcal C_D U_0 .
\end{equation}
To see this, in the term where \(y_i\) was differentiated rename \(y_0\) as \(y_i\). The contraction uses only set size. This produces the polynomial \(cf\prod(\Pi_i-y_i\Theta_i)+\sum_i k_i(g-y_i f)\Theta_i\prod_{\ell\ne i}(\Pi_\ell-y_\ell\Theta_\ell)\). Now use \(k_i\Theta_i=(x^2-1)\Pi_i'\) and \(D!/\fall{D}{|O|}=(d+u-1)!\).

\section{A labelled deletion law}\label{sec:delete}
\paragraph{The poles of the blocks.}
The denominator and numerator of the exterior block are \((F_0,A_0)=(f,g)\), and those of internal block \(i\) are \((F_i,A_i)=(\Theta_i,\Pi_i)\). Each quotient has a partial fraction decomposition
\begin{equation}\label{eq:prob}
 A_i/F_i=\sum_{p\in B_i}\frac{\lambda_{ip}}{x-r_p},
 \quad r_p\in[-1,1],\quad \lambda_{ip}>0,\quad \sum_{p\in B_i}\lambda_{ip}=1.
\end{equation}
Within each block the poles are distinct and include both endpoints. For internal blocks, \(\Theta_i=(x^2-1)\Pi_i'/k_i\) and \(\Theta_i'=(k_i+1)\Pi_i\). Rolle's theorem and the simple interior zeros of \(\Pi_i\) give the claims, with equal residues \(1/(k_i+1)\).

For the exterior block take \(0\le\theta\le\pi\).
Each \(Q_m\) is nonzero throughout this interval by simplicity of
the Legendre zeros and the endpoint values. Choose the continuous argument of \(Q_m\) starting at zero. Away from the zeros \(r\) of \(P_{m-1}\), its tangent is
\(\frac1m\sum_r \sin\theta/(\cos\theta-r)\).
Each summand has positive derivative \((1-r\cos\theta)/(\cos\theta-r)^2\). For \(m>1\) the argument increases from zero to \((m-1)\pi\), with one passage through a tangent pole at each of the \(m-1\) zeros. The argument for \(m=1\) is zero. Consequently the continuous argument \(\Phi=\arg Z\)
starting at zero increases strictly from zero to \((c-1)\pi\). Its derivative is at least two in the interior, by the leading rotation and continuity of the argument
derivatives across the tangent poles. The zeros of \(f\) are precisely the two endpoints and \(c-2\) simple interior crossings. These exhaust the degree bound \(c\). The \(c-1\) crossings of the zeros of \(g\) separate them. At each interior pole,
\(g/f=-\cot\Phi/h\) has residue \(1/\Phi'(\theta)>0\)
because \(\dd y/\dd\theta=-h\). Near \(\theta=0\),
\(P'_{m-1}(1)=m(m-1)/2\) gives
\(\Phi=(c+1)\theta/2+O(\theta^3)\). Thus \(f'(1)=(c+1)/2\)
and \(g(1)=1/2\). As \(Z(\pi-\theta)=(-1)^{c-3}\overline{Z(\theta)}\),
the two endpoint residues both equal \(1/(c+1)\).
Finally write \(Z=R+\ii hJ_0\), now with polynomial variable \(x=\cos\theta\). The polynomial identity
\[
 R^2-(x^2-1)J_0^2=\prod_{\ell=1}^3
  \bigl(P_{m_\ell-1}^2-(x^2-1)(P_{m_\ell-1}'/m_\ell)^2\bigr)
\]
uses the product over the three labelled exterior lengths. The right side has degree at most \(2(c-3)\), so \(g=R/2\) and \(f=(x^2-1)J_0/2\) have leading coefficients of equal modulus. The sum of the residues is the ratio
of the leading coefficients of \(g\) and \(f\), by expansion at
infinity. Its positivity therefore makes it one. This proves \eqref{eq:prob}.

\paragraph{The random choice of representatives.}
The exterior block has \(c\) poles and internal block \(i\) has
\(k_i+1\). Label all \(N=d+s\) pole positions, retaining separate labels for equal real numbers in different blocks. Choose one omitted block \(\ell\) with probabilities \(c/d,k_1/d,\ldots,k_s/d\). In every other block draw one representative with its law \eqref{eq:prob}, independently, giving a set \(P\) of size \(s\).
\begin{proposition}\label{prop:delete}
With the product taken over all blocks, including the exterior block,
\(G_\mu\) equals \(\frac{D!}{(d-1)!}
 \prod_{i\in\{0\}\cup I}\operatorname{lc}(F_i)\) times
\[
 \mathbb E_P\sum_{|S|=s}W(|S\cap P|)\prod_{p\notin S}(x-r_p),
 \qquad W(q)=\frac{N(s-q)!(d-1)!}{(N-q)!}.
\]
\end{proposition}
\begin{proof}
In \eqref{eq:polar} the direction chooses the omitted block and \eqref{eq:prob} chooses a representative in each other block. Indeed the differentiated slot contributes its \(F_\ell\) with
weight \(c\) or \(k_\ell\), and each other factor becomes
\[
 A_i-y_iF_i=\operatorname{lc}(F_i)\sum_{p\in B_i}\lambda_{ip}
 \left(\prod_{a\in B_i\setminus\{p\}}(x-r_a)
       -y_i\prod_{a\in B_i}(x-r_a)\right).
\]
A slot retaining its numerator deletes its representative directly. The \(j\) other slots contribute \(j\) ordinary derivatives, whose signs cancel the slot signs. For prescribed deleted set \(S\), select \(h\) of its \(q\) representatives for direct deletion. The others can be removed in \((s-h)!\) orders. The contraction
denominator is \(\fall{(N-1)}{s-h}\), so this gives
\(W(q)=\sum_{h=0}^q\binom qh/\binom{N-1}{s-h}\).
Insert \(1/\binom{N-1}{s-h}=N\int_0^1u^{s-h}(1-u)^{d+h-1}\dd u\). The binomial sum reduces the integrand to \(u^{s-q}(1-u)^{d-1}\), giving the stated value.
\end{proof}

For example, when \(s=0\) there are no deletions,
\(W(0)=1\), and \(G_\mu=f\). For three unit lengths this gives
\(G_{1,1,1}=x(x^2-1)\), or \(H_{1,1,1}=4t(1+t)\).

\section{Stability of the weighted sum}\label{sec:stable}
A real polynomial in several variables is stable if it has no zero when all variables lie in the open upper half-plane. We use two operations on such polynomials. The second is the
partial symmetrization theorem of \cite[Thm.~4.20]{bbl}.
\begin{lemma}\label{lem:slot-operations}
Polarizing one variable of degree at most \(n\) into \(n\) slots preserves
stability. A convex combination of a multiaffine stable polynomial and
its image under a transposition also preserves stability.
\end{lemma}
\begin{proof}
Fix all other arguments in the open upper half-plane. The resulting
sections may have complex coefficients and cannot vanish identically.
Polarizing a constant into zero slots leaves it unchanged. For the first
assertion, split one slot from \(F(z)\) by forming
\[
 F(z)+\frac{w-z}{n}F'(z),\qquad n\ge1.
\]
The constant case is immediate. Otherwise let \(\alpha_1,\ldots,\alpha_m\)
be the roots of \(F\), counted with multiplicity, where \(1\le m\le n\).
They have nonpositive imaginary part. At \(\Ima z>0\), write
\(S=F'(z)/F(z)=\sum_j(z-\alpha_j)^{-1}\). Then
\[
 -\Ima S\ \ge\ (\Ima z)\sum_j|z-\alpha_j|^{-2}
 \ \ge\ (\Ima z)|S|^2/n .
\]
In particular \(S\ne0\), and the sole potential zero \(w=z-n/S\)
has nonpositive imaginary part. The remaining degree in \(z\) is at most
\(n-1\). Iterating with the decreasing slot count gives the polarization
\(z^j\mapsto e_j/\binom nj\), since a single split sends \(z^j\) to
\((n-j)z^j/n+jwz^{j-1}/n\), precisely the two cases in the recursion
for normalized elementary symmetric polynomials.

For the second assertion fix \(z\) with \(\Ima z>0\) and write the two
polynomials as
\[
 A+B w=a+bz+(c+dz)w,\qquad
 \widetilde A+\widetilde B w=a+cz+(b+dz)w.
\]
Both \(\Ima(A\overline B)\) and
\(\Ima(\widetilde A\overline{\widetilde B})\) are nonnegative, by the
location of the zero in \(w\) when its coefficient is nonzero.
Set \(A_p=(1-p)A+p\widetilde A\), and define \(B_p\) likewise. Expansion gives
\[
 \Ima(A_p\overline{B_p})=(1-p)\Ima(A\overline B)
 +p\Ima(\widetilde A\overline{\widetilde B})
 +p(1-p)|b-c|^2\Ima z .
\]
This is strictly positive for \(0<p<1\) and \(b\ne c\), so
\(B_p\ne0\) and the zero lies in the lower half-plane. In the other
cases the result equals one of the original polynomials.
\end{proof}

\paragraph{A fixed set of representatives.}
Write \(z_S=\prod_{p\in S}z_p\) and \(e_j\) for the elementary
symmetric polynomial of degree \(j\). For fixed \(P\), the deleted-set polynomial \(\sum_{|S|=s}W(|S\cap P|)z_S\) is separately symmetric in the \(s\) positions of \(P\) and the other \(d\) positions. On their diagonal \(X,Y\), its coefficient at \(X^qY^{s-q}\) is
\[
 \binom sq\binom d{s-q}W(q)
   =\frac{N d!(d-1)!}{(2d)!}\binom sq\binom{2d}{d+s-q}.
\]
Thus the diagonal polynomial equals \(Nd!(d-1)!/(2d)!\) times \(Y^{-d} e_{d+s}(X^{[s]},Y^{[2d]})\), where brackets mean repeated slots. For fixed \(z_j\) in the open upper half-plane the
polynomial \(\prod_j(u+z_j)\) has all roots in the open lower half-plane.
The same holds for its successive nonconstant derivatives, since the
logarithmic derivative has strictly negative imaginary part on the closed
upper half-plane. Evaluating the derivatives at zero gives the stability
of all elementary symmetric polynomials. Separate polarization recovers the full multiaffine polynomial and preserves stability by Lemma~\ref{lem:slot-operations}. For a homogeneous multiaffine polynomial \(E\) of degree \(s\),
taking set complements gives the polynomial
\[
 (-1)^s\Big(\prod_p z_p\Big) E\big((-1/z_p)_p\big).
\]
This identity holds after clearing denominators, even where some
\(z_p=0\). It preserves stability because \(z\mapsto-1/z\) preserves
the upper half-plane. We use the resulting \emph{retention} polynomial in which the surviving labels contribute the monomial.

\paragraph{Averaging by partial transpositions.}
We now average over exactly the law of Proposition~\ref{prop:delete}. Fix candidate representatives in each block. A partial transposition \((1-p)I+p\tau\), \(0\le p\le1\), preserves multiaffine real stability \cite[Thm.~4.20]{bbl}. For every permutation \(\tau\) of labels the retention polynomial
for \(P\) is carried to that for \(\tau P\), since
\(|\tau S\cap\tau P|=|S\cap P|\). Starting with one omitted candidate, transpose the original omitted position successively with each other candidate, using as its probability the desired mass divided by the remaining mass. Once the omission has moved, later swaps involve two included candidates and fix that state. Indeed if the successive target masses are
\(a_1,\ldots,a_s\), the probability of reaching step \(j\) without a move
is \(1-\sum_{i<j}a_i\). Multiplying by \(a_j/(1-\sum_{i<j}a_i)\)
gives \(a_j\). The leftover mass stays at the initial position. Within each block, use the same construction to move its own representative to a position with prescribed residue probabilities. Swaps in an omitted block have no effect. The disjoint-block operations realize the conditional independence. Let \(B_0(X,Y)\) be the retention diagonal for the initial
representative set. Define the linear map \(M\) by separately polarizing
\(X,Y\) into these same \(s,d\) slots, performing the stated partial
transpositions and then setting \(z_p=x-r_p\). The substitution takes
the open upper half-plane into itself in every slot. Thus \(M\) sends
each real stable input of bidegree at most \((s,d)\) to a nonzero
real-rooted polynomial. In particular
\[
 (MB_0)(x)=\mathbb E_P\sum_{|S|=s}W(|S\cap P|)
                   \prod_{p\notin S}(x-r_p).
\]
All products on the right are monic of degree \(d\) and have the
same sign at each real \(x\) outside \([-1,1]\). All weights are
positive. Proposition~\ref{prop:delete} therefore gives \(\deg G_\mu=d\)
and confines all roots to \([-1,1]\).

For later use define
\[
 \delta_j(X,Y)=e_j(X^{[s]},Y^{[d]}),\qquad
 E_j(x)=e_j(x-r_1,\ldots,x-r_N).
\]
Then \(M\delta_j=E_j\). Indeed separate polarization recovers the
fully symmetric multiaffine polynomial \(e_j\) by uniqueness, and each
transposition fixes it.

\section{Simplicity in the presence of coincident roots}
We will show that any multiple root of \(MB_0\) would be a common
root of \(E_d\) and \(E_{d-1}\). The two comparisons use different
perturbations of \(B_0\).

\begin{lemma}\label{lem:pencil}
Let \(p\ne0\) and \(q\) be real polynomials such that \(p+\epsilon q\) has only real roots for all sufficiently small real \(\epsilon\) of both signs, including zero. If \(p\) has a multiple root \(r\), then \(q(r)=0\).
\end{lemma}
\begin{proof}
For any real-split polynomial \(a\), its Laguerre expression \(\Lambda(a)=a'^2-aa''\) is nonnegative on the real line. Indeed \(\Lambda(uv)=v^2\Lambda(u)+u^2\Lambda(v)\), and the assertion holds for constants and linear factors. Suppose \(p=(x-r)^hR\) with \(h\ge2\) and \(R(r)q(r)\ne0\). At each real \(x\ne r\) close to \(r\), choose the scalar \(\epsilon=2p(x)/q(x)\), which tends to zero. Keep this scalar fixed while differentiating the polynomial.
Multiplying \(\Lambda(p+\epsilon q)(x)\) by \(q(x)^2\) gives
\[
 (qp'+2pq')^2-3pq(qp''+2pq'').
\]
After division by \((x-r)^{2h-2}\) this tends to \(h(3-2h)q(r)^2R(r)^2<0\),
including the coefficient \(-2q(r)^2R(r)^2\) at \(h=2\).
This contradicts nonnegativity.
\end{proof}

\paragraph{The retention diagonal.}
For \(s=0\) the exterior block already proves simplicity. For \(s>0\), the retention diagonal has the form
\[
 B_0(X,Y)=bY^{d-s}\prod_{\alpha=1}^s(X+\lambda_\alpha Y),
 \qquad b>0,\quad\lambda_\alpha>0\text{ distinct}.
\]
Set \(A(X)=\sum_{j=0}^s a_j X^j\) for the deleted diagonal at
\(Y=1\), with its common positive prefactor removed. Then
\(a_j=\binom sj\binom{2d}{d+s-j}\). Its roots are strictly negative.
Indeed an upper half-plane root \(w\) would give a zero of its
homogenization at \((wY,Y)\) for \(Y=1+\ii\epsilon\) with small
\(\epsilon>0\). Real coefficients and strict positivity of the
coefficients exclude the remaining possibilities outside the negative
axis. The recurrence
\[
 (j+1)(d-s+j+1)a_{j+1}=(s-j)(d+s-j)a_j,\qquad a_{s+1}=0,
\]
gives, by comparing coefficients,
\[
 X(1-X)A''+[d-s+1+(d+2s-1)X]A'-s(d+s)A=0.
\]
A root \(r<0\) of multiplicity \(m\ge2\) with lowest term
\(a(X-r)^m\) would produce the nonzero coefficient
\(r(1-r)m(m-1)a\) at order \(m-2\). This proves simplicity.
Taking complements replaces the deleted diagonal by the same positive
prefactor times \(X^sY^{d-s}A(Y/X)\), proving the asserted factorization. Explicitly, a root
\(-v_\alpha\) of \(A\) gives \(Y+v_\alpha X\), hence
\(\lambda_\alpha=1/v_\alpha\).

\paragraph{First comparison.}
Suppose that \(r\) is a multiple zero of \(MB_0\), with \(s>0\).
Write \(\R[X,Y]_j\) for the homogeneous forms of degree \(j\).
For every \(V\in Y^{d-s}\R[X,Y]_s\), the polynomial
\((B_0+\epsilon V)(X,1)\) still has \(s\) simple negative roots for
all sufficiently small real \(\epsilon\). Indeed, bracket the original
roots in disjoint negative intervals with opposite endpoint signs.
Small perturbations keep all these signs and the leading coefficient
nonzero. The intervals then exhaust the degree. Homogenizing and
restoring \(Y^{d-s}\) gives a stable product. By Lemma~\ref{lem:pencil}
applied to \(MB_0+\epsilon MV\), we have \((MV)(r)=0\).
The form \(\delta_d\) belongs to this space since at most \(s\)
variables in any monomial come from the first group. Thus \(E_d(r)=0\).

\paragraph{Second comparison.}
Keep the original \(s,d\) slots, even in degree \(d-1\). Translate a
single factor \(X+\lambda_\alpha Y\) or a single factor \(Y\) in \(B_0\)
by adding a real constant \(\epsilon\). A pure factor is available since
\(d-s=c+\sum_i(k_i-1)\ge3\). Each translated product is stable, and
its image under \(M\) is a pencil with direction \(MV\), where \(V\)
is the product with that one factor omitted. Apply
Lemma~\ref{lem:pencil} separately to each pencil. This gives
\((MV)(r)=0\) for each of the \(s+1\) omissions.

The \(s\) mixed-factor omissions span \(Y^{d-s}\R[X,Y]_{s-1}\).
Indeed, at \((-\lambda_\alpha,1)\) only the product omitting factor
\(\alpha\) is nonzero among them. The pure-factor omission contributes
a nonzero \(X^sY^{d-s-1}\) term, completing a basis of
\(Y^{d-s-1}\R[X,Y]_s\). This space contains \(\delta_{d-1}\).
Linearity of \(V\mapsto(MV)(r)\) now gives \(E_{d-1}(r)=0\).
Only the vanishing values are combined in this step. Stability of
a pencil in an arbitrary linear combination of the directions would
require a separate argument.

\paragraph{Counting coincident labels.}
Put \(Q(x)=\prod_{p=1}^N(x-r_p)\). We have
\[
 E_d(x)=Q^{(s)}(x)/s!,\qquad E_d'(x)=(s+1)E_{d-1}(x).
\]
The first identity counts the \(s!\) orders of differentiation of any
\(s\) distinct factors. For the second, each \((d-1)\)-subset of
labels has \(N-d+1=s+1\) one-element extensions. Consequently
\(Q^{(s)}\) has a multiple root at \(r\).

For a real-rooted polynomial of degree \(m\) with \(k\) distinct
roots, differentiation leaves \(m-k\) roots at the old positions,
counted with multiplicity. Rolle's theorem supplies another \(k-1\),
one in each gap, exhausting the degree. Hence each multiple root of
the derivative was a root of multiplicity one higher. Working backwards
from \(Q^{(s)}\) forces at least \(s+2\) labels with value \(r\).
There are only \(s+1\) blocks, each with distinct values. This
contradiction proves simplicity. Every deletion leaves at least one
copy of each endpoint, since both occur in every block. The inverse
change of variable in Section~1 proves Theorem~\ref{thm:main}.

\paragraph{Formal proof and its scope.}
The Lean~4 companion to \cite{zuo} assumes the Narayana, cut-and-join,
connected-series and integrated-cylinder identities. The later Lean
source S2 and its verification record are private. Both use the
following directory in the \texttt{four-journal-research} repository.
\par\smallskip
{\small\noindent\begin{tabular}{@{}ll@{}}
Directory & \texttt{verification/CDM-002-DISK-READ/allprofiles}\\
Source commit & \texttt{cdea998e26b124b678c5a2ae229359f0cfb152b7}\\
Verification commit & \texttt{8b6f6e6160a3a7b6403cc291f174a0502afaa725}
\end{tabular}\par}\smallskip
\noindent
In S2, \texttt{original313\_positive\_degree} in
\texttt{AllProfiles\allowbreak KernelContract.lean} states
Theorem~\ref{thm:main} for every positive \(d\) and every permutation
of \(\{0,\ldots,d-1\}\), including the constant case. Subtracting one
from each letter preserves order, products, transitivity and the
number of distinct upper entries. S2 proves the Narayana and
cut-and-join identities and uses a disk recursion to establish
\(\partial_{p_m}\partial_{p_l}\mathcal F_1=[\xi^m\eta^l]\log\Delta\)
after the labelled time substitution, for \(m,l\ge1\) and real \(t\ne1\).
\enlargethispage*{\baselineskip}It does not formalize the derivation
of this equality from \cite[Thm.~2.7]{bccg} in Section~\ref{sec:cyl}.
The file \texttt{run.json} identifies S2 as the source. In
\texttt{build.log}, Lean~4.33.1 reports only \texttt{propext},
\texttt{Classical.choice} and \texttt{Quot.sound} as axioms for this
theorem. No external numerical certificate enters the proof.

\paragraph{AI assistance.}
ChatGPT models contributed to developing and checking the derivations and proof arguments.
They also assisted with the exact computations and the Lean formalization.
AI assistance in this revision included mathematical checking and editing.

\end{document}